\documentclass[11pt,letterpaper,reqno]{amsart}
\usepackage[T1]{fontenc}
\usepackage{lmodern}
\usepackage{tikz-cd}
\usepackage[a4paper,margin=28mm]{geometry}
\usepackage{amsmath,amssymb,amsthm,mathtools,mathrsfs,times}
\usepackage{booktabs,array}
\usepackage{microtype}
\usepackage[unicode,hidelinks]{hyperref}
\usepackage{enumitem}
\usepackage{fancyhdr}
\allowdisplaybreaks[1]
\numberwithin{equation}{section}
\newtheorem{theorem}{Theorem}[section]
\newtheorem{proposition}[theorem]{Proposition}
\newtheorem{lemma}[theorem]{Lemma}
\newtheorem{corollary}[theorem]{Corollary}
\theoremstyle{definition}

\theoremstyle{remark}
\newtheorem{remark}[theorem]{Remark}
\newcommand{\F}{\mathbb F}
\newcommand{\Q}{\mathbb Q}
\newcommand{\Z}{\mathbb Z}
\newcommand{\C}{\mathbb C}
\newcommand{\cF}{\mathcal F}

\newcommand{\cH}{\mathcal H}
\newcommand{\OO}{\mathcal O}
\newcommand{\cN}{\mathcal N}
\newcommand{\cB}{\mathcal B}
\newcommand{\cC}{\mathcal C}
\newcommand{\cL}{\mathcal L}
\newcommand{\cP}{\mathcal P}
\newcommand{\cQ}{\mathcal Q}
\newcommand{\mm}{\mathfrak m}

\newcommand{\SL}{\mathrm{SL}}
\newcommand{\GL}{\mathrm{GL}}

\newcommand{\genlegendre}[4]{%
  \genfrac{(}{)}{}{#1}{#3}{#4}%
  \if\relax\detokenize{#2}\relax\else_{\!#2}\fi
}

\DeclareMathOperator{\Span}{Span}
\DeclareMathOperator{\rank}{rank}
\DeclareMathOperator{\im}{im}
\DeclareMathOperator{\ord}{ord}

\DeclareMathOperator{\rad}{rad}

\DeclareMathOperator{\sgn}{sgn}

\title{Proportion of Hecke eigenforms with nonzero central $L$-values II}
\author{Hui Xue}
\address{School of Mathematical and Statistical Sciences\\
Clemson University\\
Clemson, SC 29634\\
USA}
\email{huixue@clemson.edu}
\date{}


\begin{document}

\vspace{-1.6em}
\begin{abstract}
We establish proportion-one nonvanishing of quadratically twisted central
$L$-values of level-one Hecke eigenforms in the weight aspect. Write
$|D|=2^st$, where $D$ is a fundamental discriminant and $t$ is odd. For
every admissible even weight $k$, the number of normalized Hecke eigenforms
whose twisted central value vanishes is at most
$\frac98\sqrt{t(k+1)}$. A sharper finite-weight bound is expressed in terms
of the residue-class grading of the Hecke algebra modulo two. Consequently the
nonvanishing proportion tends to one for every fixed fundamental
discriminant, uniformly when $|D|=o(k)$.

The main construction is a saturated integral lattice in the
full-dimensional progression image of the Kohnen plus space. Applying the
dyadic coefficient operator before the progression sieve gives a uniform
level bound for odd and even discriminants. We also prove complete
nonvanishing in every admissible weight for explicit families of
fundamental discriminants, interpret these cases through an injective
modulo-two Hecke operator, and obtain congruences modulo the square of every dyadic prime
for normalized ratios of twisted central values.
\end{abstract}
\maketitle

\section{Introduction}
\label{sec:introduction}

Let $D$ be a fundamental discriminant, with $D=1$ allowed, and let
$\chi_D(n)=\bigl(\frac Dn\bigr)$ be its Kronecker character.  Write
\begin{equation}\label{eq:discriminant-decomposition}
 |D|=2^s t,\qquad s=v_2(D)\in\{0,2,3\},\qquad
 t\geq1\text{ odd and squarefree}.
\end{equation}
We consider weights $k=2\ell\geq12$ satisfying
\begin{equation}\label{eq:admissible-weight}
 (-1)^\ell D>0.
\end{equation}
This is the condition that the functional equation of the twisted
$L$-function has sign $+1$. We call $D$ and $k$ \emph{admissible}. The twisted $L$-value $L(f\otimes\chi_D,\ell)$ is the central $L$-value.  

Let $\mathcal B_k$ be the set of normalized Hecke eigenforms in
$S_k(1)=S_k(\SL_2(\Z))$, and put
\begin{align}
 d_k&=\dim_\C S_k(1)=\#\mathcal B_k,\notag\\
 \cN_{D,k}&=\Span_\C\{f\in\mathcal B_k:
                  L(f\otimes\chi_D,\ell)\ne0\},\label{eq:nonvanishing-space}\\
 e_D(k)&=d_k-\dim_\C\cN_{D,k}.\notag
\end{align}
Thus $e_D(k)$ counts the normalized Hecke
eigenforms with vanishing twisted central $L$-value.  

The Kohnen plus space  \cite{Kohnen1980} is
\[
 \cH_\ell=S^+_{\ell+1/2}(4)
 =\left\{g\in S_{\ell+1/2}(\Gamma_0(4)):
 a_g(n)=0\text{ if }(-1)^\ell n\equiv2,3\pmod4\right\}.
\]
The  Shimura correspondence gives
\[
 \dim\cH_\ell=d_k,\qquad
 \cH_\ell=\bigoplus_{f\in\mathcal B_k}\C g_f,
 \qquad T(p^2)g_f=a_f(p)g_f\quad(p\text{ odd}).
\]
The corresponding form $g_f$ can be chosen with coefficients in the
totally real Hecke field $K_f$ of $f$;
see \cite{Kohnen1980,KZ1981}.  For an admissible $D$, write $S_D$
for the Shimura map whose Fourier coefficients are
\begin{equation}\label{eq:shimura-formula}
 a_{S_D(g)}(n)=\sum_{b\mid n}\chi_D(b)b^{\ell-1}
             a_g\bigl(|D|(n/b)^2\bigr).
\end{equation}
The Shimura correspondence and the Kohnen--Zagier formula
\cite[pp.~176--177]{KZ1981} imply
\begin{equation}\label{eq:shimura-eigenline}
 S_D(g_f)=a_{g_f}(|D|)f,\qquad \text{and}\quad
 a_{g_f}(|D|)\ne0\ \Longleftrightarrow\ L(f\otimes\chi_D,\ell)\ne0.
\end{equation}
Consequently,
\begin{equation}\label{eq:shimura-image}
 \cN_{D,k}=\im(S_D),\qquad e_D(k)=\dim\ker S_D.
\end{equation}

Our first result bounds the number of exceptional eigenforms
uniformly in the weight and the fundamental discriminant.

\begin{theorem}\label{thm:main}
Let $D$ and $k=2\ell\geq12$ be admissible and write \[
  |D|=2^s t,
  \qquad s\in\{0,2,3\},
  \qquad t\geq1 \text{ odd and squarefree}.
\]
Then
\begin{equation}\label{eq:main-explicit-bound}
 e_D(k)\leq\frac98\sqrt{t(k+1)}
          \leq\frac98\sqrt{|D|(k+1)}.
\end{equation}
Consequently, for every fixed fundamental discriminant $D$,
\begin{equation}\label{eq:main-density}
 \frac{\#\{f\in\mathcal B_k:
             L(f\otimes\chi_D,k/2)\ne0\}}{\#\mathcal B_k}
 \longrightarrow1
\end{equation}
as $k$ tends to infinity through admissible weights with $d_k>0$.
\end{theorem}

Since $d_k=k/12+O(1)$, the exceptional proportion is $O_D(k^{-1/2})$.
More precisely, for $d_k>0$,
\begin{equation}\label{eq:uniform}
 \frac{e_D(k)}{d_k}
 \leq\min\left\{1,
       \left(\frac{27}{2}+O(k^{-1})\right)\sqrt{\frac{t}{k}}\right\},
\end{equation}
with an absolute implied constant. Thus the nonvanishing proportion
tends to one uniformly when $t=o(k)$, or equivalently when
$|D|=o(k)$. 

Moreover, for some discriminants the same method excludes every exception.  Define the
following set of positive odd squarefree integers:
\begin{equation}\label{eq:C-set}
\begin{split}
 \cC={}&\{1\}
 \cup\{p:\ p\text{ prime},\ p\equiv3\text{ or }5\pmod8\}\\
 &\cup\{p:\ p\text{ prime},\ p\equiv7\pmod{16}\}\\
 &\cup\{pq:\ p,q\text{ primes},\ p\equiv3\pmod8,
                                      \ q\equiv5\pmod8\}.
\end{split}
\end{equation}

\begin{theorem}
\label{thm:universal}
Let $D$ be a fundamental discriminant whose positive odd part $t$ belongs to
$\mathcal C$.  For every admissible weight $k=2\ell\geq12$ and every
$f\in\mathcal B_k$,
\[
 L(f\otimes\chi_D,\ell)\ne0.
\]
Thus $\cN_{D,k}=S_k(1)$ in every such weight.
\end{theorem}

More precisely, the corresponding fundamental discriminants are completely listed 
below.  In each row the weight is admissible and thus satisfies
$(-1)^\ell D>0$.
\begin{center}
\begin{tabular}{@{}ll@{}}
\toprule
Odd part $t$ & Fundamental discriminants $D$\\
\midrule
$1$ & $1,\ -4,\ \pm8$\\
$p\equiv3\pmod8$ & $-p,\ 4p,\ \pm8p$\\
$p\equiv5\pmod8$ & $p,\ -4p,\ \pm8p$\\
$p\equiv7\pmod{16}$ & $-p,\ 4p,\ \pm8p$\\
$pq$, $p\equiv3\pmod8$, $q\equiv5\pmod8$
    & $-pq,\ 4pq,\ \pm8pq$\\
\bottomrule
\end{tabular}
\end{center}
Here $p,q$ denote primes. 
The set $\mathcal C$ is in fact exactly the set detected by
the injectivity criteria in Proposition \ref{prop:equivalence}. The argument also gives a sharper finite-weight bound in terms
of the graded Hecke algebra modulo two. We state this
bound in Proposition~\ref{prop:refined-exceptional-bound},
after introducing the required algebraic notation.

Theorem~\ref{thm:universal} also strengthens
Kohnen--Zagier \cite[Corollary~2, p.~180]{KZ1981}.
In our notation, their result gives, for every prime
$p\equiv5\pmod8$ and every weight $k\ge12$ with
$k\equiv4\pmod8$, an eigenform $f\in\cB_k$ such that
\[
 L(f,k/2)L(f\otimes\chi_p,k/2)\ne0.
\]
Since $1$ and every prime $p\equiv5\pmod8$ belong to $\cC$,
Theorem~\ref{thm:universal}, applied with $D=1$ and $D=p$,
gives this simultaneous nonvanishing for \emph{every}
$f\in\cB_k$ and \emph{every} weight $k\ge12$ divisible by four.

We  comment on the methods involved and their relationship with the prior work. Theorems~1.1 and~1.3 of our work \cite{Xue} give asymptotic lower nonvanishing
proportions $1/3$, $1/12$, and $1/24$ according to $s=0,2,3$.
Theorem 1.2 therein gives $\dim\cN_{1,k}\geq\lfloor k/36\rfloor+1$ for
$4\mid k$. 

The improvement to proportion one in this paper comes from preserving the full dimension of the Kohnen plus space after progression projection and reduction. The progression image is realized by half-integral weight forms of higher dyadic level, and \(U_2\)-descent shows that every integral element of its saturated lattice reduces to a polynomial in \(\delta\) of degree \(O(k)\). The resulting reduction has dimension \(d_k\), whereas the squareclass-sampling kernel has dimension only \(O_D(\sqrt{k})\). This replaces the leading term \(k/36\) in the earlier argument by the full dimension \(d_k\).
The passage from density one to complete nonvanishing comes from the unit condition stated in Proposition 2.3, which makes the sampling kernel exactly zero.

The finite theta expansion, dyadic reduction, and normalized odd
progression argument are adapted from Jin \cite{Jin}. In particular,
the odd normalized progression congruence and the case $D=1$ are already
present in that work. Theorem~\ref{thm:universal} recovers the
\emph{nonvanishing assertions} of Jin's Theorems~1 and~2, including
$D=5,13,29$ for even $\ell$ and $D=-3,-11,-19$ for odd $\ell$.
Here we include even discriminants and classify the full set of
squarefree odd parts detected by the same coefficient certificate; see Proposition \ref{prop:equivalence}.

Finally, we give an outline of the paper. Section~\ref{sec:notation} develops the modulo-two algebra needed for both
nonvanishing theorems, and proves the exact injectivity criterion of
 Proposition~\ref{prop:equivalence}.
Section~\ref{sec:projections} establishes
modularity and injectivity of the selected
progressions.
Section~\ref{sec:integral} proves the
integral reduction lemmas and constructs the
saturated progression lattice.
Section~\ref{sec:rank-transfer} compares
ranks, states the refined exceptional bound,
and proves both main theorems.
Section~\ref{sec:complete} studies individual normalized progressions,
gives a second proof of Theorem \ref{thm:universal},
and derives congruences for normalized
central values.

\section{The modulo-two Hecke algebra and the kernel estimate}
\label{sec:notation}
We recall Nicolas--Serre's structure theorems \cite{NS-order-2012,NS-structure-2012} and prove the sampler identity and kernel bounds. Earlier versions of these results appeared  in
\cite[Section 2]{Xue}.

  Set
\[
 \delta=\Delta\bmod2=\sum_{n\ge1,\ n\text{ odd}}q^{n^2},\qquad
 \cF=\Span_{\F_2}\{\delta,\delta^3,\delta^5,\ldots\}.
\]
All spans consist of finite linear combinations. For an odd integer $t$,
let $\cF_t$ be the span of $\delta^u$ with $u\equiv t\pmod8$.
For an integer $B\ge0$, put
\[
 \cF[B]=\Span_{\F_2}\{\delta^u:1\le u\le B,\ u\text{ odd}\},\qquad
 \cF_t[B]=\cF[B]\cap\cF_t.
\]
For odd primes $p$, the coefficient formula for the Hecke action $T_p(f)$ with $f\in \cF$ (\cite[Section~2]{Xue}) is
\begin{equation}\label{eq:hecke-formula}
 a_{T_p(f)}(n)=a_f(pn)+a_f(n/p)\qquad(p\text{ odd}),
\end{equation}
where a nonintegral index has coefficient zero.  The completed odd
Hecke algebra is $R=\F_2[[x,y]]$, with $x=T_3$, $y=T_5$, and
$\mm=(x,y)$; see \cite[Theorem~4.1]{NS-structure-2012}.

For odd $u=\sum_{i\ge0}\epsilon_i2^i$, define the binary quantities
\[
 n_3(u)=\sum_{i\ge0}\epsilon_{2i+1}2^i,\qquad
 n_5(u)=\sum_{i\ge0}\epsilon_{2i+2}2^i,\qquad
 h(u)=n_3(u)+n_5(u),
\]
and set
\begin{equation}\label{eq:L-definition}
 L(0)=0,\qquad
 L(B)=1+\max_{\substack{1\le u\le B\\u\text{ odd}}}h(u)
 \quad(B\ge1).
\end{equation}
The estimates quoted from \cite[(2.4) and Lemma~2.3]{Xue} are
\begin{align}
 \mm^{L(B)}\cF[B]&=0,& L(B)&<\tfrac32\sqrt B\quad(B\ge1),
 \label{eq:nilpotence-estimates}\\
 0\le\nu_t:=\ord_{\mm}(T_t)&\le h(t),&
 h(t)&<\tfrac32\sqrt t-1,\qquad\nu_1=0.
 \label{eq:nu-estimates}
\end{align}
Here and below $t$ is odd and squarefree.

For all positive odd $n$, use the standard Hecke operator $T_n$, with
$T_1=1$, characterized by
\[
 a_{T_nf}(m)=\sum_{d\mid(n,m)}a_f(nm/d^2).
\]
In particular $a_{T_nf}(1)=a_f(n)$. Its prime-power recurrence is
$T_{p^{j+1}}=T_pT_{p^j}+T_{p^{j-1}}$ for $j\geq1$. 

Let $e(f)=a_f(1)$ be the first  coefficient functional. The perfect pairing $(T,f)\mapsto e(Tf)$
identifies $\mathcal F$ with the continuous dual of $R=\F_2[[x,y]]$; see
\cite[Theorem~5.1]{NS-structure-2012}. Its adapted basis satisfies
\begin{equation}\label{eq:adapted}
 e(x^iy^jm(a,b))=\begin{cases}1,&(i,j)=(a,b),\\0,&\text{otherwise}.
 \end{cases}
\end{equation}
Moreover, $xm(a,b)=m(a-1,b)$ and $ym(a,b)=m(a,b-1)$, with a
negative index interpreted as zero \cite[Theorem~6.1]{NS-structure-2012}.
The first four vectors are 
\begin{equation} \label{eq:special-basis}
m(0,0)=\delta, \quad m(1,0)=\delta^3,
\quad m(0,1)=\delta^5, \quad \text{and} \quad m(1,1)=\delta^7.  
\end{equation}
The coefficient formula gives $T_p\mathcal F_r\subseteq\mathcal F_{pr}$. Consequently
\begin{equation}\label{eq:grading}
 \mathcal F_r=\operatorname{Span}_{\F_2}
 \{m(a,b):3^a5^b\equiv r\pmod8\}.
\end{equation}
Indeed, a vector of $\mathcal F_r$ pairs trivially with $x^iy^j$ unless
$3^i5^jr\equiv1\pmod8$, and the perfect pairing separates the four
support summands. The operator grading \cite[Section~7]{NS-structure-2012}
and multiplicativity also give
\begin{equation}\label{eq:operatorgrading}
T_t=x^\varepsilon y^\eta Q_t(x^2,y^2),\qquad
 Q_t\in\F_2[[X,Y]],\qquad
 t\equiv3^\varepsilon5^\eta\pmod8,
 \quad\varepsilon,\eta\in\{0,1\},
\end{equation}
for positive odd squarefree $t$.

For positive odd squarefree $t$, we define the sampling map $\mathscr{A}_t$  (\cite[(2.5)]{Xue}) 
\begin{equation} \label{eq:At-function}
\mathscr{A}_t:\cF\longrightarrow\prod_{n\ge1,\ n\text{ odd}}\F_2,
 \qquad \mathscr{A}_t(f)=(a_f(tn^2))_{n\ge1\text{ odd}}.
\end{equation}

The following result is similar to \cite[Lemmas~2.1 and 2.2]{Xue}. For completeness, we include a proof. 
\begin{lemma}\label{lem:sampler}
(1) The map $\mathscr A_1$ is injective
on $\cF_1$.\\
(2) 
For odd squarefree $t$, the map $\mathscr A_t$
satisfies \[\ker(\mathscr{A}_t|_{\cF_t})=\ker(T_t|_{\cF_t}).\]
Both assertions remain valid under scalar extension to any field of
characteristic two.
\end{lemma}

\begin{proof}
We prove both assertions over an arbitrary field
$\kappa$ of characteristic two, using the
scalar-extended spaces throughout. The sampling
maps then take values in sequences over $\kappa$.

The prime-power Hecke relation shows that
$T_{p^{2j}}$ is a monic polynomial of degree $j$
in $T_p^2$. Triangular inversion therefore gives
\[
  T_p^{2a}\in
  \operatorname{Span}_{\F_2}
  \{T_1,T_{p^2},\ldots,T_{p^{2a}}\}
  \qquad(a\geq0).
\]
Multiplicativity at the distinct primes $3$ and $5$
expresses every $T_3^{2a}T_5^{2b}$ as a finite
$\F_2$-linear combination of operators
$T_{n^2}$ with $n$ positive and odd.

Suppose that
$f\in\cF_1\otimes_{\F_2}\kappa$
satisfies $a_f(n^2)=0$ for every positive odd $n$.
The grading of the adapted basis gives a finite
expansion
\[
  f=\sum_{a,b\geq0}c_{a,b}\,m(2a,2b).
\]
Since $e(T_{n^2}f)=a_f(n^2)$, the preceding Hecke
relations imply
\[
  e(T_3^{2a}T_5^{2b}f)=0
  \qquad(a,b\geq0).
\]
The adapted-basis pairing identifies the left-hand
side with $c_{a,b}$. Hence every $c_{a,b}$ is zero,
proving injectivity of $\mathscr A_1$.

Now let $t$ be positive, odd, and squarefree, and let
$f\in\mathcal F_t\otimes_{\F_2}\kappa$.
As
$T_tf\in\cF_1\otimes_{\F_2}\kappa$,
for every positive odd $n$, the coefficient formula
for $T_t$ and squarefreeness of $t$ give
\begin{equation}\label{eq:sampler-divisor-identity}
  a_{T_tf}(n^2)
  =
  \sum_{b\mid(t,n)}
  a_f\!\left(t(n/b)^2\right).
\end{equation}
If $\mathscr A_tf=0$, the right-hand side vanishes for every
$n$. The injectivity of $\mathscr A_1$ then gives $T_tf=0$.

Conversely, suppose $T_tf=0$. Isolating the term
$b=1$ gives
\[
  a_f(tn^2)
  =
  -\sum_{\substack{b\mid(t,n)\\b>1}}
  a_f\!\left(t(n/b)^2\right).
\]
Every $n/b$ on the right is smaller than $n$.
Starting with $n=1$, induction gives
$a_f(tn^2)=0$ for every positive odd $n$.
Thus $\mathscr A_tf=0$, completing the proof.
\end{proof}

We next bound the dimension of the kernel of an operator on a
finite-dimensional subspace of $\cF$.  
For nonnegative integers $\nu$ and $L$, define
\begin{equation}
 \beta_\nu(L)=
 \begin{cases}
 \nu L-\dfrac{\nu(\nu-1)}2,&L\geq\nu,\\[4pt]
 \dfrac{L(L+1)}2,&0\leq L<\nu.
 \end{cases}
\end{equation}
 Thus $\beta_0(L)=\beta_\nu(0)=0$ and
$\beta_\nu(L)\leq\nu L$. The following result strengthens  \cite[Proposition~2.5]{Xue}.

\begin{lemma} \label{lem:kernel}
For $0\ne T\in R$ of order $\nu$ and every integer $L\geq0$,
\begin{equation}\label{eq:length}
 \dim_{\F_2}R/(\mm^L,T)=\beta_\nu(L).
\end{equation}
If $\kappa$ is a field of characteristic two and
$W\subseteq\cF[B]\otimes_{\F_2}\kappa$, then
\begin{equation} \label{eq:kernel-T}
 \dim_\kappa\ker(T|_W)\leq\beta_\nu(L(B))\leq\nu L(B).
\end{equation}
If $W\subseteq\cF_t[B]\otimes\kappa$, then
\begin{equation}\label{eq:kernelW}
 \dim_\kappa\ker(\mathscr A_t|_W)
 =\dim_\kappa\ker(T_t|_W)
 \leq\beta_{\nu_t}(L(B)).
\end{equation}
Writing $t\equiv3^\varepsilon5^\eta\pmod8$ as in
\eqref{eq:operatorgrading}, one also has
\begin{equation}\label{eq:gradedkernelW}
 \begin{split}
 \dim_\kappa\ker(\mathscr A_t|_W)
 &\leq\beta_{(\nu_t-\varepsilon-\eta)/2}
 \left(\max\left\{0,
 \left\lceil\frac{L(B)-\varepsilon-\eta}{2}\right\rceil
 \right\}\right)\\
 &\leq\frac{\nu_t\bigl(L(B)+1\bigr)}4.
 \end{split}
\end{equation}
The subspace $W$ need not be Hecke stable.
\end{lemma}
\begin{proof}
The continuous-dual description identifies
$\textrm{Ann}_{\cF}(\mm^L)$ with the dual $(R/\mm^L)^*$. The kernel of $T$ on this
dual is thus dual to $R/(\mm^L,T)$. To compute its length, first suppose
$L\geq\nu$. Since $\nu=\ord_{\mm}(T)$, multiplication by $T$
 induces an injection
\[
 R/\mm^{L-\nu}\longrightarrow R/\mm^L
\]
whose image is $(T,\mm^L)/\mm^L$. Subtracting dimensions gives
\[
 \frac{L(L+1)}2-\frac{(L-\nu)(L-\nu+1)}2
 =\nu L-\frac{\nu(\nu-1)}2.
\]
For $L<\nu$, the quotient is $R/\mm^L$. These formulas include the case
$L=\nu=0$, with $\mm^0=R$. They prove \eqref{eq:length}.

For the bound \eqref{eq:kernel-T}, since $\mm^{L(B)}\cF[B]=0$ implies $\cF[B]\subseteq \operatorname{Ann}_{\mathcal F}(\mm^{L(B)})$,
\[
\begin{aligned}
\dim_\kappa\ker(T|_W)
&\le
\dim_\kappa\ker\!\left(
T\bigm|_{\operatorname{Ann}_{\cF}(\mm^{L(B)})\otimes_{\F_2}\kappa}
\right)\\
&=
\dim_{\F_2}R/(\mm^{L(B)},T)\\
&=
\beta_\nu(L(B))
\le \nu L(B).
\end{aligned}
\]

For the graded bound, put $X=x^2$ and $Y=y^2$.
By \eqref{eq:grading},
\[
 \cF_t=\Span_{\F_2}
 \{m(2a+\varepsilon,2b+\eta):a,b\geq0\}.
\]
The actions of $X$ and $Y$ lower $a$ and $b$, so this space is the
continuous dual of $\F_2[[X,Y]]$. Moreover,
\begin{equation}\label{eq:sector-isomorphism}
 x^\varepsilon y^\eta:
 \cF_t\xrightarrow{\ \sim\ }\cF_1,
 \qquad m(2a+\varepsilon,2b+\eta)\longmapsto m(2a,2b).
\end{equation}
Thus the kernel of $T_t$ on $\cF_t$ equals the kernel of
$Q_t(X,Y)$.

The basis of $\textrm{Ann}_{\cF}(\mm^L)$ consists of the $m(i,j)$ with
$i+j<L$. In the indicated residue class, this is the condition
\[
 2(a+b)+\varepsilon+\eta<L,
 \quad\text{equivalently}\quad
 a+b<\max\left\{0,
 \left\lceil\frac{L-\varepsilon-\eta}{2}\right\rceil\right\}.
\]
For $L=L(B)$, it follows that $W$ is annihilated by
\[
 (X,Y)^{\max\{0,\lceil(L(B)-\varepsilon-\eta)/2\rceil\}}.
\]
Apply the length calculation \eqref{eq:length} in $\F_2[[X,Y]]$
to $Q_t$, whose order is $(\nu_t-\varepsilon-\eta)/2$.
This proves the first inequality in \eqref{eq:gradedkernelW}.
The second follows from $\beta_\nu(L)\leq\nu L$ and
\[
 \frac{\nu_t-\varepsilon-\eta}{2}\leq\frac{\nu_t}{2},
 \qquad
 \max\left\{0,
 \left\lceil\frac{L(B)-\varepsilon-\eta}{2}\right\rceil\right\}
 \leq\frac{L(B)+1}{2}.
\]
Lemma~\ref{lem:sampler} identifies the sampler kernel.
\end{proof}

The next result establishes criteria that are needed for the complete nonvanishing statement in Theorem \ref{thm:universal}.
\begin{proposition} \label{prop:equivalence}
Let $t$ be a positive odd squarefree integer, and choose
$r\in\{1,3,5,7\}$ with $r\equiv t\pmod8$. Write
$t\equiv3^\varepsilon5^\eta\pmod8$, with
$\varepsilon,\eta\in\{0,1\}$. The following are equivalent:
\begin{enumerate}
\item $t\in\cC$;
\item $a_{\delta^r}(t)=1$;
\item $[x^\varepsilon y^\eta]T_t=1$;
\item $T_t:\cF_t\longrightarrow\cF_1$ is injective;
\item $T_t:\cF_t\longrightarrow\cF_1$ is an isomorphism;
\item $\mathscr A_t$ is injective on $\cF_t$;
\item $\nu_t=\varepsilon+\eta$.
\end{enumerate}
\end{proposition}

\begin{proof}
\emph{Structural equivalences: conditions \textup{(2)--(7)}.}
The operator grading gives
\begin{equation}\label{eq:certificate-factorization}
 T_t=x^\varepsilon y^\eta Q_t(x^2,y^2),
 \qquad Q_t(X,Y)\in\F_2[[X,Y]].
\end{equation}
The first four adapted-basis vectors are
\[
 m(0,0)=\delta,\qquad m(1,0)=\delta^3,\qquad
 m(0,1)=\delta^5,\qquad m(1,1)=\delta^7.
\]
Thus $\delta^r=m(\varepsilon,\eta)$, and
\[
 x^2\delta^r=y^2\delta^r=0,
 \qquad x^\varepsilon y^\eta\delta^r=\delta.
\]
Applying \eqref{eq:certificate-factorization} to $\delta^r$ and using
$e(T_t\delta^r)=a_{\delta^r}(t)$ therefore yields
\begin{equation}\label{eq:certificatehecke}
 T_t\delta^r
 =Q_t(0,0)\delta
 =\bigl([x^\varepsilon y^\eta]T_t\bigr)\delta
 =a_{\delta^r}(t)\delta.
\end{equation}
In particular, conditions (2) and (3) are equivalent, and both say
that $Q_t(0,0)=1$.

Suppose that (3) holds. Then $Q_t$ is a unit in $\F_2[[X,Y]]$.
The operators $Q_t(x^2,y^2)$ and its inverse preserve $\cF_t$ and
act by finite sums on each vector, since every vector is annihilated
by a sufficiently high power of $\mm$. Thus $Q_t(x^2,y^2)$ is an
automorphism of $\cF_t$. Moreover, the grading of the adapted basis
gives
\[
 \cF_t=\Span_{\F_2}
 \{m(2a+\varepsilon,2b+\eta):a,b\geq0\},
 \qquad
 \cF_1=\Span_{\F_2}\{m(2a,2b):a,b\geq0\},
\]
and
\[
 x^\varepsilon y^\eta m(2a+\varepsilon,2b+\eta)=m(2a,2b).
\]
Hence $x^\varepsilon y^\eta:\cF_t\to\cF_1$ is an isomorphism.
Together with \eqref{eq:certificate-factorization}, this proves (5).
Clearly (5) implies (4). Conversely, if (3) fails, then
\eqref{eq:certificatehecke} gives $T_t\delta^r=0$, with
$0\ne\delta^r\in\cF_t$. Thus $T_t$ is not injective, proving that
(4) implies (3).

The sampler identity
\[
 \ker(\mathscr A_t|_{\cF_t})=\ker(T_t|_{\cF_t})
\]
proves the equivalence of (4) and (6). Finally, $T_t\ne0$, since
$e(T_t\delta^t)=a_{\delta^t}(t)=1$. Therefore $Q_t\ne0$, and
\eqref{eq:certificate-factorization} gives
\begin{equation}\label{eq:certificate-order}
 \nu_t=\varepsilon+\eta+
       2\ord_{(X,Y)}Q_t.
\end{equation}
Thus (7) is equivalent to $Q_t(0,0)=1$, and conditions (2)--(7)
are equivalent.

\medskip
\emph{Arithmetic classification: equivalence with condition \textup{(1)}.}
For every odd prime $p$, Nicolas--Serre \cite[Section~7]{NS-structure-2012} give
\begin{equation}\label{eq:primecertificates}
 \begin{aligned}
 [x]T_p=1&\quad\Longleftrightarrow\quad p\equiv3\pmod8,\\
 [y]T_p=1&\quad\Longleftrightarrow\quad p\equiv5\pmod8,\\
 [xy]T_p=1&\quad\Longleftrightarrow\quad p\equiv7\pmod{16}.
 \end{aligned}
\end{equation}
Every $T_p$ has zero constant term, and squarefreeness gives
\[
 T_t=\prod_{p\mid t}T_p.
\]
We determine when the coefficient in (3) is one by considering the
number of prime factors of $t$.

\smallskip
\noindent\emph{Case 1: $t=1$.}
Here $\varepsilon=\eta=0$ and $T_1=1$, so the required constant
coefficient is one.

\smallskip
\noindent\emph{Case 2: $t$ is prime.}
If $t\equiv1\pmod8$, the required coefficient is the constant term
and is zero. In the other three residue classes,
\eqref{eq:primecertificates} shows that the coefficient is one
exactly for the prime members of $\cC$.

\smallskip
\noindent\emph{Case 3: $t$ has two prime factors.}
Each factor $T_p$ has zero constant term, while the target monomial
$x^\varepsilon y^\eta$ has degree at most two. A nonzero contribution
must therefore take a linear term from each factor. The only possible
target is $xy$. By \eqref{eq:primecertificates}, it occurs exactly
when one prime is $3\pmod8$ and the other is $5\pmod8$. In this
case the linear terms are respectively $x$ and $y$, so there is
exactly one contribution and the coefficient is one.

\smallskip
\noindent\emph{Case 4: $t$ has at least three prime factors.}
Then $T_t\in\mm^3$, so the coefficient of
$x^\varepsilon y^\eta$, whose degree is at most two, is zero.

\smallskip
These four cases give precisely $t\in\cC$. Thus (1) is equivalent
to (3), completing the proof.
\end{proof}

Finally, we recall some facts on the divisor convolution. For odd positive $b$ put $u_t(b)=1$ if $(b,t)=1$ and $u_t(b)=0$ otherwise.
For sequences on positive odd integers, define
\begin{equation}\label{eq:convolution}
 (C_tz)(n)=\sum_{\substack{b\mid n\\(b,t)=1}}z(n/b).
\end{equation}
Then $C_tz=u_t*z$ is Dirichlet convolution. Since $u_t(1)=1$, its inverse
is determined recursively by
\[
 z(1)=(C_tz)(1),\qquad
 z(n)=(C_tz)(n)-\sum_{\substack{b\mid n,\ b>1\\(b,t)=1}}z(n/b).
\]
Equivalently its inverse convolution kernel is $b\mapsto\mu(b)u_t(b)$. This is proved in \cite[Lemma 4.2]{Xue}.

\section{Progression projections and nonvanishing seeds}
\label{sec:projections}
We select the coefficients needed by the odd part of the $D$-th Shimura
lift while retaining the dimension of the entire plus space. We first
prove the transformation law and cusp properties of the projection
directly. Removing its dyadic factor before applying a sieve gives the
uniform level bound used in the quantitative argument.

\subsection{Modularity of the selected progression}

We use the usual theta automorphy factor.  With
$\theta(z)=\sum_{n\in\Z}q^{n^2}$ and
$\gamma=\left(\begin{smallmatrix}a&b\\c&d\end{smallmatrix}\right)
\in\Gamma_0(4)$, the classical theta transformation law is
\begin{equation}\label{eq:theta-transformation}
 \theta(\gamma z)=j_\theta(\gamma,z)\theta(z),\qquad
 j_\theta(\gamma,z)=\epsilon_d^{-1}
          \left(\frac c d\right)(cz+d)^{1/2},
\end{equation}
with the standard square-root and quadratic-symbol conventions;
$\epsilon_d=1$ for $d\equiv1\pmod4$ and $\epsilon_d=i$ for
$d\equiv3\pmod4$.  See \cite{Kohnen1980} for this convention.
In particular, $j_\theta(\gamma,z)^4=(cz+d)^2$.
A form of weight $\ell+1/2$ in this paper transforms by
$j_\theta^{2\ell+1}$.

For $u=2^st$ with $s\geq0$ and $t>0$ odd, put $M=2^{s+3}$
and $\zeta_M=e^{2\pi i/M}$. Define the progression projection map
\begin{equation}\label{eq:P}
 \cP_ug(z)=\frac1M\sum_{j\bmod M}\zeta_M^{-uj}g(z+j/M)
        =\sum_{\substack{n\geq0\\n\equiv u \,(M)}}a_g(n)q^n=\sum_{\substack{n\geq0\\n\equiv t \,(8)}}a_g(2^s n)q^{2^sn}.
\end{equation}
Every selected index has exact $2$-adic valuation $s$.

\begin{lemma}
\label{lem:affine-cusp-bounds}
Let $w=\ell+\tfrac12$, where
$\ell\in\Z_{\geq0}$, and let $g$ be holomorphic
on the upper half-plane. Suppose that
\[
  F=g^4\in M_{4w}(\Gamma_0(N)).
\]
For finitely many matrices
\[
  A_j=
  \begin{pmatrix}
    a_j&b_j\\
    0&d_j
  \end{pmatrix}
  \in\GL_2^+(\Q),
  \qquad a_j,d_j>0,
\]
and constants $u_j\in\C$, put
\[
  H(z)=\sum_j u_jg(A_jz).
\]
For every
\[
  \sigma=
  \begin{pmatrix}
    a_\sigma&b_\sigma\\
    c_\sigma&d_\sigma
  \end{pmatrix}
 \in {\SL}_2(\Z),
\]
one has
\[
  |c_\sigma z+d_\sigma|^{-w}|H(\sigma z)|
  =O(1)
  \qquad(\operatorname{Im}z\longrightarrow\infty),
\]
uniformly in $\operatorname{Re}z$. If $F$ is cuspidal,
the right-hand side is
$O(e^{-\eta_\sigma\operatorname{Im}z})$
for some $\eta_\sigma>0$.

Consequently, if $H$ satisfies the weight-$w$
transformation law with the theta multiplier and
a quadratic character on $\Gamma_0(N')$, where
$4\mid N'$, then $H$ is holomorphic at every cusp.
If $F$ is cuspidal, then $H$ is cuspidal.
\end{lemma}

\begin{proof}
Put $K=4w$ and use the integral-weight slash operator
\[
  (F|_K A)(z)
  =
  (\det A)^{K/2}(c_Az+d_A)^{-K}F(Az).
\]
Fix $\sigma\in\mathrm{SL}_2(\Z)$. For each $j$,
choose $\sigma_j\in\mathrm{SL}_2(\Z)$ with
\[
  \sigma_j\infty=A_j\sigma\infty.
\]
Changing its sign if necessary, we may write
\[
  A_j\sigma=\sigma_j B_j,
  \qquad
  B_j=
  \begin{pmatrix}
    \alpha_j&\beta_j\\
    0&\delta_j
  \end{pmatrix},
  \qquad \alpha_j,\delta_j>0.
\]
Hence
\[
  (F|_K A_j\sigma)(z)
  =
  \left(\frac{\alpha_j}{\delta_j}\right)^{K/2}
  (F|_K\sigma_j)
  \left(\frac{\alpha_jz+\beta_j}{\delta_j}\right).
\]
The Fourier expansion of $F|_K\sigma_j$ is bounded
as the imaginary part tends to infinity, and decays
exponentially if $F$ is cuspidal. These bounds are
uniform in the real part and are preserved by the
displayed positive affine change of variable.

The bottom row of $A_j\sigma$ is
$d_j(c_\sigma,d_\sigma)$, so
\[
  |c_\sigma z+d_\sigma|^{-K}
  |g(A_j\sigma z)|^4
  =
  \left(\frac{d_j}{a_j}\right)^{K/2}
  \bigl|(F|_K A_j\sigma)(z)\bigr|.
\]
Taking fourth roots and summing proves the asserted
bounds. Once the transformation law for $H$ is known,
boundedness gives holomorphy at the cusps, and
exponential decay gives cuspidality. Equivalently,
one may apply the integral-weight cusp criterion
to $H^4$.
\end{proof}

\begin{lemma}\label{lem:projection-modularity}
Let $\ell,s\geq0$ be integers and let $t$ be positive and odd. With $u=2^st$ and
$M=2^{s+3}$, the map $\cP_u$ satisfies
\[
 \cP_u:M_{\ell+1/2}(\Gamma_0(4))
       \longrightarrow M_{\ell+1/2}(\Gamma_0(M^2)).
\]
It also preserves cuspidality.
\end{lemma}

\begin{proof}
Put $\tau_j=\left(\begin{smallmatrix}1&j/M\\0&1\end{smallmatrix}\right)$.
For $\gamma=\left(\begin{smallmatrix}a&b\\c&d\end{smallmatrix}\right)
\in\Gamma_0(M^2)$, choose $j'$ modulo $M$ with
$j'\equiv da^{-1}j\pmod M$. Direct multiplication gives
\begin{equation}\label{eq:projectionfactorization}
 \tau_j\gamma=\gamma_j\tau_{j'},\qquad
 \gamma_j=\begin{pmatrix}
 a+jc/M & b+(jd-aj')/M-cjj'/M^2\\
 c & d-cj'/M
 \end{pmatrix}.
\end{equation}
All entries of $\gamma_j$ are integral, its determinant is one, and
$\gamma_j\in\Gamma_0(M^2)\subseteq\Gamma_0(4)$.

Write $d_j=d-cj'/M$. If $c\ne0$, write $c=2^vc_0$ with $c_0$ odd,
allowing $c_0$ to be negative. Since $v\geq2s+6$, one has
\[
 d_j\equiv d\pmod{8|c_0|}.
\]
For odd integers $n$ coprime to $c$, the function
$n\mapsto\left(\frac{c}{n}\right)$ is periodic modulo a divisor of
$8|c_0|$. Indeed, remove square factors from $c$ and replace its signed
squarefree part by its associated fundamental discriminant; their
Kronecker symbols agree on odd integers coprime to $c$, and the resulting
quadratic character has conductor dividing $8|c_0|$. This reasoning
includes negative $c$ and negative $n$. Consequently
\[
 \epsilon_{d_j}=\epsilon_d,\qquad
 \left(\frac{c}{d_j}\right)=\left(\frac{c}{d}\right).
\]
The square-root arguments agree as well, since
$c(z+j'/M)+d_j=cz+d$. Thus
$j_\theta(\gamma_j,z+j'/M)=j_\theta(\gamma,z)$.
When $c=0$, the same conclusion is immediate from $d_j=d$.

The map $j\mapsto j'$ permutes the residues modulo $M$. Moreover,
$ad\equiv1\pmod M$ gives $j\equiv a^2j'\pmod M$, and every odd
integer $a$ satisfies $a^2\equiv1\pmod8$. Hence
\[
 u(a^2-1)\equiv0\pmod M,
 \qquad \zeta_M^{-uj}=\zeta_M^{-uj'}.
\]
Applying \eqref{eq:projectionfactorization} to the sum in \eqref{eq:P}
and reindexing proves its asserted scalar transformation law.

The projection $P_ug$ is a finite linear combination
of the rational translates $g(z+j/M)$. Since
\[
  g^4\in M_{4\ell+2}(\Gamma_0(4))
\]
has trivial character,
Lemma~\ref{lem:affine-cusp-bounds} gives the required
cusp bounds. Together with the transformation law
proved above, this shows that $P_ug$ is holomorphic
at every cusp of $\Gamma_0(M^2)$.

If $g$ is cuspidal, then $g^4$ is cuspidal, and the
exponential bounds in the same lemma show that
$P_ug$ is cuspidal.
\end{proof}

\subsection{Removing the dyadic factor before the sieve}

For a Fourier series $g=\sum_n a_g(n)q^n$, define the $U_d$-operator and residue sieve by
\[
 U_dg=\sum_n a_g(dn)q^n
     =\frac1d\sum_{j=0}^{d-1}g\bigl((z+j)/d\bigr),\qquad
 S_{8,r}g=\sum_{n\equiv r\, (8)}a_g(n)q^n.
\]

For $s\in\{0,2,3\}$ and the representative
$r\in\{1,3,5,7\}$ of $t\bmod8$, define
\begin{equation}\label{eq:Q}
 \cQ_{s,r}g=S_{8,r}U_{2^s}g
   =\sum_{\substack{m\geq1\\m\equiv r\, (8)}}a_g(2^sm)q^m.
\end{equation}
The two selected series are related via
\begin{equation}\label{eq:P-Q-relation}
 \cP_{|D|}g(z)=\cQ_{s,r}g(2^sz),
 \qquad \text{or equivalently}\quad  \cP_{|D|}g(q)=\cQ_{s,r}g(q^{2^s}).
\end{equation}

\begin{lemma}\label{lem:Qmod}
For $s\in\{0,2,3\}$ and $r\in\{1,3,5,7\}$, one has
\[
 \cQ_{s,r}:M_{\ell+1/2}(\Gamma_0(4))
 \longrightarrow
 M_{\ell+1/2}(\Gamma_0(64),\chi_{2^s}),\qquad
 \chi_{2^s}(d)=\left(\frac{2^s}{d}\right).
\]
Here $\chi_{2^s}$ is trivial for $s=0,2$ and equals $\chi_8$ for $s=3$. The map also preserves
cuspidality.
\end{lemma}
\begin{proof}
By Bringmann--Kane \cite[Lemma~2.3(1)]{BK2021}, the operator $U_d$ sends
half-integral weight forms of level $N$, with $4\mid N$ and character
$\chi$, to functions transforming on
\[
 \Gamma_0\bigl(4\operatorname{lcm}(N/4,\rad(d))\bigr)
 \quad\text{with character }\chi\chi_{4d}.
\]
Their slash convention is the inverse of
$j_\theta^{2\ell+1}$ in \eqref{eq:theta-transformation}, so the formula applies
with exactly the convention used here. Taking $N=4$ gives the
following sufficient levels and characters:
\[
 \begin{array}{c|ccc}
 s&0&2&3\\\hline
 \text{level of }U_{2^s}g&4&8&8\\
 \text{character}&1&1&\chi_8.
 \end{array}
\]
For the sieve, use \cite[Lemma~2.3(2)]{BK2021} with $M=8$ and $L=1$.
The special hypothesis $M\mid24$ holds. If $N_\chi$ is the conductor
of the character, its asserted group is
\[
 \Gamma_0\bigl(\operatorname{lcm}(N,64,8N_\chi,8)\bigr)
 =\Gamma_0(64),
\]
since $(N,N_\chi)$ is $(4,1)$, $(8,1)$, or $(8,8)$. The character
is unchanged. This proves the required transformation law.

Both $U_d$ and $S_{8,r}$ are finite linear combinations
of rational affine substitutions, and their
composition has the same property.
Lemma~\ref{lem:affine-cusp-bounds}, applied to the
original form $g$, therefore gives the cusp bounds
for $\cQ_{s,r}g$. Combined with the transformation law
established above, these bounds prove holomorphy at
every cusp and preservation of cuspidality.
\end{proof}

\subsection{Nonzero projections and injectivity}

 We recall the introductory
Theorem~(ii) of \cite[pp.~543--544]{BFH1990} in the following form. Let $F$ be a  cuspidal newform  of even weight $k=2\ell$ and trivial character, and let $S$ be a finite set of primes containing the primes dividing its level. If
$\varepsilon(F)\in\{1,-1\}$ is its root number, there is a fundamental discriminant $E_0$ such that
\begin{equation} \label{eq:BFHseed}
 \varepsilon(F)E_0>0,\qquad
 \chi_{E_0}(p)=1\quad(p\in S),\qquad
 L(F\otimes\chi_{E_0},\ell)\ne0.
\end{equation}
The middle condition says that every prime in $S$ splits in
$\Q(\sqrt{E_0})$. 
Note that this statement does not assume  the  central value
$L(F,\ell)$ is nonzero.

\begin{lemma}\label{lem:injective}
Let $D$ and $k=2\ell\geq12$ be admissible, and write $|D|=2^st$ and
$r\equiv t\pmod8$. The projection $\cP_{|D|}$ is nonzero on every
eigenform $g_f$ corresponding to $f\in\cB_k$. Both $\cP_{|D|}$ and
$\cQ_{s,r}$ are injective on $\cH_\ell$.
\end{lemma}
\begin{proof}
For $f\in\cB_k$, take the quadratic twist $F=f\otimes\chi_D$.
It is a newform with trivial character, level $D^2$, and root number
\[
 \varepsilon(F)=(-1)^\ell\sgn(D)=+1.
\]
Apply \eqref{eq:BFHseed} with $S$ the primes dividing $2D$. The
resulting discriminant $E_0$ is positive. Splitting at $2$ gives
$E_0\equiv1\pmod8$, and splitting at the other primes in $S$ gives
$(E_0,D)=1$. Thus $DE_0$ is fundamental, and 
\[
 |DE_0|\equiv|D|\pmod{2^{s+3}},\qquad
 L(f\otimes\chi_{DE_0},\ell)
   =L(F\otimes\chi_{E_0},\ell)\ne0.
\]
The Kohnen--Zagier formula \eqref{eq:shimura-eigenline}, applied to $DE_0$,
now gives $a_{g_f}(|DE_0|)\ne0$. This coefficient belongs to the
selected progression, so $\cP_{|D|}g_f\ne0$.

For an odd prime $p$, the half-integral weight Hecke formula is
\[
 a_{T(p^2)g}(n)=a_g(p^2n)
   +\left(\frac{(-1)^\ell n}{p}\right)p^{\ell-1}a_g(n)
   +p^{2\ell-1}a_g(n/p^2),
\]
where a nonintegral index has coefficient zero. Multiplication or
division of a selected index by $p^2$ preserves the progression:
$p^2\equiv1\pmod8$ and all selected indices have $2$-adic valuation $s$.
Hence $\cP_{|D|}$ commutes with $T(p^2)$. Its nonzero images
$\cP_{|D|}g_f$ are simultaneous eigenvectors with eigenvalues $a_f(p)$
for all odd primes $p$. Strong multiplicity one for newforms makes
these odd eigensystems distinct as $f$ varies in $\cB_k$.
Simultaneous eigenvectors with distinct eigensystems are linearly
independent, proving injectivity of $\cP_{|D|}$. Equation \eqref{eq:P-Q-relation}
then proves injectivity of $\cQ_{s,r}$.
\end{proof}

\begin{remark}
The auxiliary discriminant $E_0$ may depend on $f$.  Its role is to
give one nonzero coefficient in the selected progression.  Thus the
argument proves injectivity without presupposing nonvanishing for the
fixed twist $D$.
\end{remark}

\section{Integral reduction and saturated lattices}
\label{sec:integral}

Choose a number field $K_0$ containing the Fourier coefficients of a
basis of $\cH_\ell$ and of every normalized eigenform in $\cB_k$.
Fix an embedding $K_0\hookrightarrow\overline{\Q}_2$, and choose a
finite extension $E/\Q_2$ containing its image. Write $\OO$ for the
valuation ring of $E$, $\varpi$ for a uniformizer, and $\kappa$ for the
residue field. All scalar extensions below are algebraic scalar
extensions of spaces with algebraic Fourier expansions. Transformation
laws, products, and coefficient maps are first established over number
fields and then extended to $E$. A bar denotes coefficientwise reduction
modulo $\varpi$ when the series is integral.
Recall that an $\OO$-submodule $N$ of a torsion-free
$\OO$-module $M$ is called \emph{saturated} if $M/N$
is torsion-free. Since $\OO$ is a discrete valuation
ring with uniformizer $\varpi$, this is equivalent to
\[
N\cap\varpi M=\varpi N,
\]
or, equivalently, to injectivity of the natural map
\[
N/\varpi N\longrightarrow M/\varpi M.
\]

Let $D$ and $k\ge12$ be admissible. Write $|D|=2^s t$,
and let $r\in\{1,3,5,7\}$ represent $t\pmod8$.
Our goal is to construct a saturated lattice in the
progression image $\cQ_{s,r}(\cH_{\ell,E})$ whose reduction
$W$ satisfies
\[
  \dim_\kappa W=d_k,
  \qquad
  W\subseteq
  \cF_t[4(k+1)]
  \otimes_{\F_2}\kappa.
\]
Projection preserves the dimension in characteristic
zero; saturation will preserve this dimension under
reduction.

An integral series in this progression lattice need
not have an integral preimage in $\cH_{\ell,E}$.
This causes no difficulty for the rank comparison:
the odd coefficients of the Shimura lift depend only
on the selected progression coefficients. We can
therefore use the entire saturated lattice while
keeping the relevant coefficient map integral.

We first establish the integral bases needed to
control Fourier denominators. We then use dyadic
descent to bound the degree of the reduced series,
and finally construct the lattice in
Lemma~\ref{lem:lattice}.

\subsection{A finite integral theta expansion}

For a nonzero holomorphic modular form $F$ of integral weight $w$ and
trivial character on $\Gamma_0(N)$, the valence formula gives
\begin{equation}\label{eq:valence-bound}
 \ord_\infty F\le
 \frac{w}{12}[\SL_2(\Z):\Gamma_0(N)].
\end{equation}
 The two indices needed below are
$[\SL_2(\Z):\Gamma_0(16)]=24$ and
$[\SL_2(\Z):\Gamma_0(2)]=3$.

\begin{lemma}[Finite integral theta expansion]\label{lem:theta-basis}
Let $N\geq1$ be an odd integer, and put
\[
 A(z)=\theta(4z),\qquad
 B(z)=\frac{\theta(z)-\theta(4z)}2.
\]
The forms
\begin{equation}\label{eq:theta-basis}
 M_j=A^{N-j}B^j,\qquad 0\leq j\leq N,
\end{equation}
form a basis of the space $M_{N/2}(\Gamma_0(16))$. They have integral Fourier
coefficients and satisfy $M_j=q^j+O(q^{j+1})$. The coordinates of a form
in this basis belong to the field generated by its first $N+1$ Fourier
coefficients. After scalar extension to $E$, integral Fourier
coefficients imply integral basis coordinates. Every form in this
scalar-extended space has bounded Fourier denominators.
\end{lemma}

\begin{proof}
For $\gamma=\left(\begin{smallmatrix}a&b\\c&d\end{smallmatrix}\right)
\in\Gamma_0(16)$, set
\[
 \gamma'=\begin{pmatrix}a&4b\\c/4&d\end{pmatrix}\in\Gamma_0(4).
\]
Then $4\gamma z=\gamma'(4z)$. Since $d$ is odd,
$\bigl(\frac4d\bigr)=1$ and
$\bigl(\frac{c/4}{d}\bigr)=\bigl(\frac cd\bigr)$, so the theta
transformation law shows that $A$ and $\theta$ have the same automorphy
factor on $\Gamma_0(16)$. 

Apply Lemma~\ref{lem:affine-cusp-bounds} to $g=\theta$
and the substitution $z\mapsto4z$. Since
$\theta^4\in M_2(\Gamma_0(4))$, this gives the cusp
bounds for $\theta(4z)$. The transformation law just
established therefore shows that $A$ is holomorphic
at every cusp of $\Gamma_0(16)$. It follows that
$B=(\theta-A)/2$ is holomorphic there as well.

 Their Fourier expansions are
\[
 A=1+2\sum_{n\geq1}q^{4n^2},\qquad
 B=\sum_{\substack{n\geq1\\n\ \mathrm{odd}}}q^{n^2}.
\]
These prove the integrality and leading-term assertions, and hence the
linear independence of the forms in \eqref{eq:theta-basis}.

For an arbitrary form $G$ in the stated space, define successively
\begin{equation}\label{eq:theta-elimination}
 \alpha_j=[q^j]\left(G-\sum_{i<j}\alpha_iM_i\right),
 \qquad 0\leq j\leq N.
\end{equation}
The remainder $R_0=G-\sum_{j=0}^N\alpha_jM_j$ has order at least
$N+1$. If it were nonzero, the identity
$j_\theta(\gamma,z)^4=(cz+d)^2$ would give
$R_0^4\in M_{2N}(\Gamma_0(16))$ with trivial character and order at
least $4N+4$. This contradicts \eqref{eq:valence-bound}, whose upper bound is
$(2N)24/12=4N$. Thus $R_0=0$, proving spanning.

The recursion \eqref{eq:theta-elimination} uses only the first $N+1$
coefficients of $G$ and integer coefficients of the $M_j$. It proves the
field-of-coordinates assertion and, by induction, the integrality of
coordinates when the input coefficients lie in $\OO$. The basis and
these identities extend algebraically to $E$. Finally, a single power
of $\varpi$ clears the denominators of the finitely many coordinates
$\alpha_j\in E$. Since the $M_j$ are integral, it clears all Fourier
denominators of $G$.
\end{proof}

Apply this lemma with $N=2\ell+1=k+1$. Restriction from $\Gamma_0(4)$
to $\Gamma_0(16)$ shows, in particular, that every element of
$\cH_{\ell,E}$ has bounded Fourier denominators.

\subsection{Descent to level two and reduction modulo two}
The following level-lowering property of $U_2$ is the special case
$p=2$, $N=2^b$, and trivial character of
\cite[Corollary~10.2.6(b), p.~346]{CohenStromberg};
see also \cite[Proposition~13.2.5(a), pp.~519--520]
{CohenStromberg} for the proof.
The coefficient formula immediately gives preservation
of integral Fourier coefficients.

\begin{lemma} \label{lem:U2-lowering}
Let $w$ be an even nonnegative integer and $b\ge2$.  Then
\[
 U_2:M_w(\Gamma_0(2^b))\longrightarrow
       M_w(\Gamma_0(2^{b-1})),\qquad
 U_2F(z)=\frac12\sum_{j=0}^1F\left(\frac{z+j}{2}\right).
\]  The coefficient formula
$a_{U_2F}(n)=a_F(2n)$ shows that the operator preserves integral
Fourier coefficients, also after algebraic scalar extension to $E$.
\end{lemma}

To control the reduction modulo $2$ after lowering the level, we use an integral
basis of $M_{4h}(\Gamma_0(2))$ whose reductions are
$1,\delta,\ldots,\delta^h$.

\begin{lemma}\label{lem:level-two-basis}
Write $w=4h$ with $h\ge0$, and set
\[
 E_4(z)=1+240\sum_{n\ge1}\sigma_3(n)q^n,\qquad
 B_4(z)=\frac{E_4(z)-E_4(2z)}{240},
 \qquad \sigma_3(n)=\sum_{d\mid n}d^3.
\]
The forms
\begin{equation}\label{eq:level-two-basis}
 E_4^{h-j}B_4^j,\qquad 0\le j\le h,
\end{equation}
are a basis of $M_w(\Gamma_0(2))$.  They have integral Fourier
coefficients and leading terms $q^j$ with coefficient one.
An element of the scalar-extended space with Fourier coefficients
in $\OO$ has integral coordinates in this basis.  Its reduction is
a polynomial in $\delta$ of degree at most $h$.
\end{lemma}

\begin{proof}
Both $E_4(z)$ and $E_4(2z)$ are holomorphic of weight four on
$\Gamma_0(2)$.  For $m$ odd and $v\ge0$, direct subtraction of
their Fourier expansions gives
\[
 a_{B_4}(2^vm)=2^{3v}\sigma_3(m).
\]
Thus $B_4$ is integral and begins with $q$.  For odd $m$, pairing
the divisors $d$ and $m/d$ shows that $\sigma_3(m)$ is odd exactly
when $m$ is a square.  The coefficients with $v\ge1$ are even.
Consequently
\begin{equation}\label{eq:level-two-reductions}
 \overline{E_4}=1,\qquad \overline{B_4}=\delta.
\end{equation}
The forms in \eqref{eq:level-two-basis} have distinct monic leading
terms $q^0,\ldots,q^h$.  Successive elimination of these coefficients
from any weight-$w$ level-two form leaves a remainder of order at
least $h+1$.  If nonzero, that remainder would contradict the
valence bound $w[\SL_2(\Z):\Gamma_0(2)]/12=w/4=h$.
This proves the basis assertion.

The coefficient elimination uses integral monic series, so its
coordinates are integral whenever the input series is integral.
This argument extends algebraically to $E$.  Reducing the basis
using \eqref{eq:level-two-reductions} gives the claimed polynomial
and its degree bound.
\end{proof}

Combining the preceding two lemmas with Frobenius, we obtain a
polynomial expression in $\delta$ for the reduction of an integral
Fourier series of half-integral weight and dyadic level, with an
explicit degree bound.

\begin{lemma}
\label{lem:dyadic-reduction}
Let $a\geq4$, let $k=2\ell$, and let $\chi$ be a quadratic character modulo $2^a$, with the trivial character allowed. If
\[
 Z\in M_{\ell+1/2}(\Gamma_0(2^a),\chi)_E
\]
has Fourier coefficients in $\OO$, then
\begin{equation}\label{eq:dyadic-degree}
 \overline Z\in\kappa[\delta],\qquad
 \deg_\delta\overline Z\leq2^{a-4}(k+1).
 \end{equation}
\end{lemma}

\begin{proof}
Put $e=2^{a-1}$ and $K=2^{a-2}(k+1)$. Since $4\mid e$,
$\chi^e=1$, and $j_\theta^4=(cz+d)^2$, the power $Z^e$ has integral
weight $K$ and trivial character on $\Gamma_0(2^a)$. Also $4\mid K$.
These statements hold after extension to $E$ because products of
modular forms are algebraic polynomial maps.

Apply Lemma~\ref{lem:U2-lowering} to $Z^e$ successively $a-1$ times. With
$U_{2^{a-1}}=U_2^{a-1}$ we obtain
\[
 F_0=U_{2^{a-1}}(Z^e)\in M_K(\Gamma_0(2))_E
\]
with integral coefficients. If $Z=\sum_{n\geq0}z_nq^n$, Frobenius in
characteristic two gives
\begin{equation}\label{eq:Frobenius-descent}
 \overline{Z^e}=\sum_{n\geq0}\overline{z_n}^{\,e}q^{en},\qquad
 \overline{F_0}=\sum_{n\geq0}\overline{z_n}^{\,e}q^n.
\end{equation}
By Lemma~\ref{lem:level-two-basis},
$\overline{F_0}=P(\delta)$ for a polynomial of degree at most $K/4$.
As $\kappa$ is a finite field of characteristic $2$, the map $\sigma:u\mapsto u^e$ is an
automorphism. Applying $\sigma^{-1}$ coefficientwise in
\eqref{eq:Frobenius-descent}, and using that the coefficients of
$\delta$ lie in $\F_2$, gives
\[
 \overline Z=\sigma^{-1}(P)(\delta).
\]
Its degree is at most $K/4=2^{a-4}(k+1)$, as required.
\end{proof}

\subsection{The saturated lattice in the full progression image}
Fix an admissible $D$, write $|D|=2^st$, and let
$r\in\{1,3,5,7\}$ represent $t\pmod8$. We work directly with the
 projection $\cQ_{s,r}$ of Section~\ref{sec:projections}. This
places every dyadic case at the same level before reduction.

\begin{lemma}\label{lem:lattice}
Let
\begin{equation}\label{eq:lattice}
 V_E=\cQ_{s,r}(\cH_{\ell,E}),\qquad
 \cL=V_E\cap\OO[[q]].
\end{equation}
Then $\cL$ is a full $\OO$-lattice in $V_E$, of rank
$d_k$, and is saturated in $\OO[[q]]$.
Coefficientwise reduction identifies $\cL/\varpi\cL$ with a subspace
\begin{equation}\label{eq:W}
 W\subseteq\cF_t[B(k)]\otimes_{\F_2}\kappa,
 \qquad B(k)=4(k+1),\qquad \dim_\kappa W=d_k.
\end{equation}
\end{lemma}
\begin{proof}
The relation \eqref{eq:P-Q-relation} between $\cP_{|D|}$ and $\cQ_{s,r}$, together with
Lemma~\ref{lem:injective}, gives $\dim_E V_E=d_k$. If $d_k=0$, all
assertions are immediate; so we suppose $d_k>0$. By
Lemma~\ref{lem:theta-basis}, a basis of $\cH_{\ell,E}$ can be scaled to
have integral Fourier coefficients. Since $\cQ_{s,r}$ only
selects and reindexes coefficients,  their images give a basis $v_1,\ldots,v_{d_k}$ of $V_E$ lying in $\OO[[q]]$.

Coefficient functionals separate points of $V_E$. Since $V_E$ is
finite-dimensional, finitely many of them span its dual. Choose
$n_1,\ldots,n_{d_k}$ such that the matrix
\[
 C=\bigl(a_{v_j}(n_i)\bigr)_{i,j}
\]
is invertible over $E$.
If $Z=\sum_{j=1}^{d_k}a_jv_j\in\cL$, then
\[
 C(a_1,\ldots,a_{d_k})^{\mathsf T}
 =
\bigl(a_Z(n_1),\ldots,a_Z(n_{d_k})\bigr)^{\mathsf T}
 \in\OO^{d_k}.
\]
 Thus, in these basis coordinates,
\begin{equation}\label{eq:lattice-bounds}
 \OO^{d_k}\subseteq\cL\subseteq C^{-1}\OO^{d_k}.
\end{equation}
The module on the right is finite free over $\OO$. As $\OO$ is
Noetherian, its submodule $\cL$ is finitely generated. It is
torsion-free, hence free over the discrete valuation ring $\OO$; the
inclusions \eqref{eq:lattice-bounds} give its rank as $d_k$.

We next verify that $\cL$ is saturated in $\OO[[q]]$.
If $Z\in\cL\cap\varpi\OO[[q]]$, then
$Z/\varpi\in V_E$ because $V_E$ is an $E$-vector space,
and $Z/\varpi\in\OO[[q]]$ by assumption. Hence
$Z/\varpi\in\cL$, proving
\begin{equation}\label{eq:saturation}
 \cL\cap\varpi\OO[[q]]=\varpi\cL.
\end{equation}
Thus coefficientwise reduction induces an injection
\[
 \cL/\varpi\cL\hookrightarrow\kappa[[q]].
\]
Let $W$ denote its image. Since $\cL$ is free of rank $d_k$,
we obtain
\[
 \dim_\kappa W
 =\dim_\kappa(\cL/\varpi\cL)
 =d_k.
\]

By Lemma~\ref{lem:Qmod},
\[
 V_E\subseteq S_{\ell+1/2}(\Gamma_0(64),\chi_{2^s})_E.
\]
Lemma~\ref{lem:dyadic-reduction}, with $a=6$, shows that every element of
$W$ belongs to $\kappa[\delta]$ and has degree at most $4(k+1)$.

It remains to impose the support condition. For a positive exponent
$j=2^vu$ with $u$ odd, Frobenius and the support of $\delta$ give
\[
 \delta^j(q)=\delta^u(q^{2^v}),\qquad
 \textrm{Supp}(\delta^j)\subseteq
 \{n:v_2(n)=v,\ n/2^v\equiv u\pmod8\}.
\]
The classes indexed by $(v,u\bmod8)$ are disjoint. Within each class,
the powers of $\delta$ remain linearly independent because their
leading terms are the distinct $q^j$. An element of $W$ has zero
constant term and is supported only on $n\equiv r\pmod8$, so its
polynomial can use only odd powers $\delta^u$ with $u\equiv r\pmod8$.
Together with the degree bound, this proves \eqref{eq:W}.
\end{proof}

\section{Proof of the nonvanishing theorems}
\label{sec:rank-transfer}
The lattice of Lemma~\ref{lem:lattice} can contain integral projected
series whose preimages have nonintegral coefficients outside the
selected progression. The odd coefficients of the Shimura lift depend
only on the selected coefficients. The resulting rank comparison is
the common input for the proportion-one estimate
and the complete-nonvanishing criterion.

\begin{proposition}\label{prop:rank-comparison}
Let $W\subseteq\cF_t[B(k)]\otimes\kappa$ be the reduction of the
saturated lattice in Lemma~\ref{lem:lattice}. Then
\begin{equation}\label{eq:rank-comparison}
 e_D(k)\leq\dim_\kappa\ker(\mathscr A_t|_W)
          =\dim_\kappa\ker(T_t|_W).
\end{equation}
\end{proposition}

\begin{proof}
Every $Z\in V_E=\cQ_{s,r}(\cH_{\ell,E})$ has a unique preimage
$g\in\cH_{\ell,E}$. Define the odd-output map
\[
 \mathscr S_D^{\mathrm{odd}}:V_E\longrightarrow
       \prod_{\substack{n\geq1\\n\text{ odd}}}E,
 \qquad
 \mathscr S_D^{\mathrm{odd}}(Z)
       =(a_{S_D(g)}(n))_{n\geq1,\ n\text{ odd}}.
\]
For odd $n$ and every divisor $b$ of $n$, the index $t(n/b)^2$ is
congruent to $r\pmod8$. Formula~\eqref{eq:shimura-formula} therefore gives
\begin{equation}\label{eq:odd-output}
 \bigl(\mathscr S_D^{\mathrm{odd}}(Z)\bigr)_n
 =\sum_{b\mid n}\chi_D(b)b^{\ell-1}
                      a_Z\bigl(t(n/b)^2\bigr),
 \qquad n\text{ odd}.
\end{equation}
Thus this map sends the lattice $\cL$ into the product of copies of $\OO$.
For odd $b$, the reduction of $\chi_D(b)b^{\ell-1}$ is one when
$(b,t)=1$ and zero otherwise. Under the identification $\cL/\varpi\cL=W$, its reduction is
\begin{equation}\label{eq:reduced-odd-output}
 \overline{\mathscr S_D^{\mathrm{odd}}}=(C_t\circ \mathscr A_t)|_W.
\end{equation}
Since $C_t$ is invertible and $\dim_\kappa W=d_k$, the reduced map $\overline{\mathscr S_D^{\mathrm{odd}}}$
has rank $d_k-\dim_\kappa\ker(\mathscr A_t|_W)$.

Choose an $\OO$-basis of $\cL$. A minor nonzero modulo $\varpi$
in its output matrix uses only finitely many output coordinates and
remains nonzero over $E$. Hence
\[
 \rank_E\mathscr S_D^{\mathrm{odd}}
 \geq d_k-\dim_\kappa\ker(\mathscr A_t|_W).
\]
Although the chosen lattice basis need not be globally algebraic, it
differs by an invertible matrix over $E$ from the scalar extension of
a $K_0$-basis of $\cQ_{s,r}(\cH_{\ell,K_0})$.
The coefficient map is defined over $K_0$, and its ranks over
$K_0$, $E$, and $\C$ agree, since each is detected by a finite
coefficient minor. The full Shimura lift map has at least this rank.
Equation~\eqref{eq:shimura-image} proves the inequality in
\eqref{eq:rank-comparison}, and Lemma~\ref{lem:sampler} proves its equality.
\end{proof}

\begin{proposition}
\label{prop:refined-exceptional-bound}
Let $D$ and $k=2\ell\geq12$ be admissible, and write
$|D|=2^s t$. Choose $\varepsilon,\eta\in\{0,1\}$ such
that
\[
  t\equiv3^\varepsilon5^\eta\pmod8.
\]
Put
\[
  B(k)=4(k+1),
  \qquad
  \alpha_t=\frac{\nu_t-\varepsilon-\eta}{2},
\]
and
\[
  \Lambda_t(k)=
  \max\left\{
    0,
    \left\lceil
      \frac{L(B(k))-\varepsilon-\eta}{2}
    \right\rceil
  \right\}.
\]
Then
\begin{equation}\label{eq:graded-exceptional-bound}
  e_D(k)\leq
  \min\left\{
    d_k,
    \beta_{\alpha_t}\bigl(\Lambda_t(k)\bigr)
  \right\}.
\end{equation}
One also has
\begin{equation}\label{eq:coarse-refined-bound}
  e_D(k)\leq
  \min\left\{
    d_k,
    \beta_{\nu_t}\bigl(L(B(k))\bigr),
    \frac{\nu_t\bigl(L(B(k))+1\bigr)}4
  \right\}.
\end{equation}
\end{proposition}

\begin{proof}
The factorization
$T_t=x^\varepsilon y^\eta Q_t(x^2,y^2)$ gives
\[
  \alpha_t
  =\operatorname{ord}_{(X,Y)}Q_t
  \in\Z_{\geq0}.
\]
Let $W$ be the reduction of the saturated lattice
in Lemma~\ref{lem:lattice}.
Proposition~\ref{prop:rank-comparison} gives
\[
  e_D(k)\leq\dim_\kappa\ker(\mathscr A_t|_W).
\]
Since
$W\subseteq\cF_t[B(k)]
\otimes_{\F_2}\kappa$,
the estimate \eqref{eq:gradedkernelW} of Lemma~\ref{lem:kernel}
gives
\[
  \dim_\kappa\ker(\mathscr A_t|_W)
  \leq
  \beta_{\alpha_t}\bigl(\Lambda_t(k)\bigr)
  \leq
  \frac{\nu_t\bigl(L(B(k))+1\bigr)}4.
\]
The ungraded estimate in the same lemma gives
\[
  \dim_\kappa\ker(\mathscr A_t|_W)
  \leq
  \beta_{\nu_t}\bigl(L(B(k))\bigr).
\]
Combining these inequalities with $e_D(k)\leq d_k$
proves both claims.
\end{proof}

\begin{proof}[Proof of Theorem~\ref{thm:main}]
By \eqref{eq:coarse-refined-bound}, 
\[
e_D(k)\leq \frac{\nu_t\bigl(L(B(k))+1\bigr)}4.
\]
Suppose first that $t\leq B(k)$. By \eqref{eq:nilpotence-estimates} and \eqref{eq:nu-estimates}, 
\begin{align*}
 e_D(k)&\leq\frac{\nu_t\bigl(L(B(k))+1\bigr)}4\\
 &<\left(\frac34\sqrt t-\frac12\right)
       \left(\frac34\sqrt{B(k)}+\frac12\right)\\
 &=\frac9{16}\sqrt{tB(k)}
       +\frac38\left(\sqrt t-\sqrt{B(k)}\right)-\frac14
 <\frac9{16}\sqrt{tB(k)}.
\end{align*}
If $t>B(k)$, the dimension bound gives
\[
 e_D(k)\leq d_k\leq\frac{k}{12}
       <\frac9{16}B(k)<\frac9{16}\sqrt{tB(k)}.
\]
Since $\frac9{16}\sqrt{tB(k)}=\frac98\sqrt{t(k+1)}$, this proves
\eqref{eq:main-explicit-bound}. The asymptotic $d_k=k/12+O(1)$ proves
\eqref{eq:main-density} and the uniform estimate \eqref{eq:uniform}.
\end{proof}

Using the lattice argument we now supply the first proof of Theorem \ref{thm:universal}. 
\begin{proof}[First proof of Theorem~\ref{thm:universal}]
If $t\in\cC$, Proposition~\ref{prop:equivalence} says that $\mathscr A_t$
is injective on $\cF_t$, also after extending scalars to $\kappa$.
It is therefore injective on $W$, and
Proposition~\ref{prop:rank-comparison} gives $e_D(k)=0$.
Equivalently, the factor $Q_t$ in \eqref{eq:operatorgrading} is a
unit, so the exact graded estimate \eqref{eq:gradedkernelW} has
$\beta_0=0$ and gives the same conclusion.
\end{proof}

\section{Complete nonvanishing and normalized central values}
\label{sec:complete}

Section~\ref{sec:rank-transfer} proves the
two nonvanishing theorems by comparing ranks.
We now study the selected progression of an
individual half-integral weight eigenform.
We show that the coefficient of $q^r$ in the
 progression $\cQ_{s,r}g$ is nonzero and
can be used to normalize the entire series.
Its normalized reduction is a single power
of $\delta$.

For odd discriminants, this is the normalized
progression congruence of
Jin~\cite[equation~(5)]{Jin}.
We extend it to the even-discriminant cases
using the uniform dyadic reduction established
above. The resulting congruence gives a second
proof of Theorem~\ref{thm:universal}
and determines the reductions of the corresponding
Fourier coefficient ratios. Squaring these ratios
and applying the Kohnen--Zagier formula yields
the central-value congruences below.

Let $D$ be an admissible fundamental discriminant, and write $|D|=2^st$.  Let
$r\in\{1,3,5,7\}$ satisfy $r\equiv t\pmod8$, and put
\begin{equation} \label{eq:D0}
 D_0=\sgn(D)2^sr.
\end{equation}
Then $D_0$ is fundamental and admissible.

\begin{proposition}\label{prop:normalized}
Let $f\in\cB_k$, and choose its corresponding eigenform
$g=\sum_{n\geq1}c(n)q^n\in\cH_\ell$ with coefficients in $K_f$. Then
\[c(|D_0|)\ne0.\]
For every dyadic prime $\lambda\mid2$ of $K_f$, let $\OO_\lambda$ be the
valuation ring of the completion $K_{f,\lambda}$, with residue field
$\kappa_\lambda$. One has
\begin{equation}\label{eq:normalized}
 \sum_{\substack{m\geq1\\m\equiv r\ (8)}}
       \frac{c(2^sm)}{c(|D_0|)}q^m\in\OO_\lambda[[q]],
 \qquad
 \overline{\sum_{\substack{m\geq1\\m\equiv r\ (8)}}
       \frac{c(2^sm)}{c(|D_0|)}q^m}=\delta^r.
\end{equation}
\end{proposition}
\begin{proof}
Fix a prime $\lambda\mid2$. By Lemma~\ref{lem:injective}, the selected
progression is nonzero. The bounded-denominator argument in
Lemma~\ref{lem:lattice} shows that the valuations of its nonzero
coefficients are bounded below. They lie in a discrete set, so one can
choose a coefficient $\rho$ of minimum valuation. The series
\[
 P=\overline{\rho^{-1}
       \sum_{\substack{m\geq1\\m\equiv r\ (8)}}c(2^sm)q^m}
\]
is therefore well-defined and nonzero. Lemmas~\ref{lem:dyadic-reduction}
and~\ref{lem:lattice} give $P\in\cF_r\otimes\kappa_\lambda$.

For an odd prime $p$, the half-integral weight Hecke equation at an
index $2^sm$ in the selected progression is
\[
 c(2^sp^2m)
 +\left(\frac{(-1)^\ell2^sm}{p}\right)p^{\ell-1}c(2^sm)
 +p^{2\ell-1}c(2^sm/p^2)
 =a_f(p)c(2^sm).
\]
All coefficients here remain in the same progression, because
$p^2\equiv1\pmod8$. The eigenvalues $a_f(p)$ are algebraic integers.
Dividing by $\rho$ and reducing modulo $\lambda$ gives 
\begin{equation}\label{eq:reducedhalfhecke}
 a_P(p^2m)+\mathbf1_{p\nmid m}a_{P}(m)+a_P(m/p^2)
 =\overline{a_f(p)} a_P(m).
\end{equation}
The same equality holds for indices $m$ outside the selected progression,
since all its terms are zero. Applying \eqref{eq:hecke-formula} twice shows that
the left side of \eqref{eq:reducedhalfhecke} is the coefficient of $q^m$ in $T_p^2P$. Thus
\begin{equation}\label{eq:squarehecke}
 T_p^2P=\overline{a_f(p)}P.
\end{equation}

The adapted-basis formulas \eqref{eq:adapted} imply that $T_3$ and
$T_5$ are locally nilpotent on $\cF\otimes\kappa_\lambda$. Since
$P\ne0$, its eigenvalues under their squares must be zero. Hence
\[
 \begin{split}
 P\in\ker T_3^2\cap\ker T_5^2
 &=\Span_{\kappa_\lambda}
       \{m(0,0),m(1,0),m(0,1),m(1,1)\}\\
 &=\Span_{\kappa_\lambda}\{\delta,\delta^3,\delta^5,\delta^7\}.
 \end{split}
\]
Indeed, the first square eliminates all adapted-basis indices with
first coordinate at least two, and the second eliminates those with
second coordinate at least two. These four powers of $\delta$ have
disjoint supports modulo eight. Since $P$ is supported on $r$, one has
$P=\gamma\delta^r$ for some $\gamma\in\kappa_\lambda^\times$.
Its coefficient at $q^r$ is $\gamma$, so $c(2^sr)/\rho$ is a unit.
In particular $c(|D_0|)\ne0$, and division by that unit gives
\eqref{eq:normalized}.
\end{proof}

Taking the coefficient of $q^t$ in
Proposition~\ref{prop:normalized}
gives a direct proof of Theorem \ref{thm:universal},
together with a dyadic unit statement for the
relevant Fourier coefficient ratio.

\begin{proof}[Second proof of Theorem~\ref{thm:universal}]
Let $f\in\cB_k$ and $g=\sum_{n\geq1}c(n)q^n\in\cH_\ell$ be its corresponding
half-integral weight eigenform over $K_f$, and let $D_0$ be as in
\eqref{eq:D0}.
By Proposition~\ref{prop:normalized}, $c(|D_0|)\ne0$, and comparison
of the coefficient of $q^t$ in \eqref{eq:normalized} gives
\[
 \overline{\frac{c(|D|)}{c(|D_0|)}}=a_{\delta^r}(t)
\]
at every dyadic prime. If $t\in\cC$, Proposition~\ref{prop:equivalence}
says that the right side is one. Thus $c(|D|)/c(|D_0|)$ is a unit
at every such prime, and in particular $c(|D|)\ne0$.
Equation~\eqref{eq:shimura-eigenline} proves the theorem.
\end{proof}

The normalized progression congruence also gives arithmetic
information about individual central $L$-values. For every
admissible fundamental discriminant $D$,
Proposition~\ref{prop:normalized} determines the reduction
of the coefficient ratio $c(|D|)/c(|D_0|)$ at each dyadic prime. The Kohnen--Zagier formula relates the square
of this coefficient ratio to a normalized ratio of central
$L$-values. This relation yields integrality at every
dyadic prime and, using $r\equiv t\pmod8$, a congruence
modulo the square of each such prime. We record these
conclusions in the following corollary.

\begin{corollary} \label{cor:ratios}
Let $f\in\cB_k$, let $D$ be an admissible fundamental discriminant,
and write $|D|=2^st$.  Define the ratio
\begin{equation}\label{eq:Lratio}
 R_f(D;D_0)=\sqrt{\frac rt}\,
       \frac{L(f\otimes\chi_D,\ell)}
            {L(f\otimes\chi_{D_0},\ell)}.
\end{equation}
This number belongs to $K_f$ and is integral at every prime
$\lambda\mid2$. At every such prime,
\begin{equation}\label{eq:Lratioreduction}
 R_f(D;D_0)\equiv a_{\delta^r}(t)
       \pmod{\lambda^2\OO_\lambda},
\end{equation}
where $a_{\delta^r}(t)$ is represented by $0$ or $1$ in $\Z$.
Consequently the ratio is a unit at every dyadic place if and only if
$t\in\cC$. More precisely, it is congruent to $1$ modulo
$\lambda^2\OO_\lambda$ when $t\in\cC$, and it belongs to
$\lambda^2\OO_\lambda$ when $t\notin\cC$.
\end{corollary}

\begin{proof}
Choose the corresponding half-integral weight eigenform $g=\sum c(n)q^n$ over the totally real field $K_f$.
 For
every dyadic prime $\lambda\mid2$, Proposition~\ref{prop:normalized} gives
\begin{equation}\label{eq:coefficientratio}
 u_D:=\frac{c(|D|)}{c(|D_0|)}\in\OO_\lambda\cap K_f,
 \qquad \overline{u_D}=a_{\delta^r}(t).
\end{equation}
Dividing the two Kohnen--Zagier formulas
\cite[Theorem~1, formula~(3)]{KZ1981} yields
\[
 \frac{L(f\otimes\chi_D,\ell)}
      {L(f\otimes\chi_{D_0},\ell)}
 =\left(\frac rt\right)^{\ell-1/2}u_D^2.
\]
Hence
\begin{equation}\label{eq:algebraicLratio}
 R_f(D;D_0)=\left(\frac rt\right)^\ell u_D^2\in K_f.
\end{equation}
Since $r/t$ is a dyadic unit, this also proves integrality of $R_f(D;D_0)$ at $\lambda$.

Take $a_{\delta^r}(t)\in \{0,1\}$ as its representative in $\Z$.
Equation~\eqref{eq:coefficientratio} gives
$u_D-a_{\delta^r}(t)\in\lambda\OO_\lambda$, so
\[
 \begin{split}
 u_D^2-a_{\delta^r}(t)
 &=2a_{\delta^r}(t)\bigl(u_D-a_{\delta^r}(t)\bigr)
   +\bigl(u_D-a_{\delta^r}(t)\bigr)^2\\
 &\in\lambda^2\OO_\lambda.
 \end{split}
\]
Also $r\equiv t\pmod8$, implying
\[
 \left(\frac rt\right)^\ell-1
 \in8\OO_\lambda\subseteq\lambda^2\OO_\lambda.
\]
Together with \eqref{eq:algebraicLratio}, these prove
\eqref{eq:Lratioreduction}. Finally, Proposition~\ref{prop:equivalence}
identifies $a_{\delta^r}(t)=1$ exactly when $t\in\cC$, proving the remaining
assertions.
\end{proof}

\section*{Acknowledgment}
The author's research is partially supported by Simons Foundation grant MPS-TSM-00007911. 

\bibliographystyle{plain}
\bibliography{reference}

\end{document}